\documentclass[11pt]{article}
\usepackage[T1]{fontenc}
\usepackage{lmodern,microtype}
\usepackage[margin=1in]{geometry}
\usepackage{amsmath,amssymb,amsthm,booktabs,array}
\usepackage{tikz}
\usepackage[hidelinks,pdftitle={Varshamov--Tenengolts Codes Are Optimal up to an Exponentially Small Factor},pdfauthor={Yeow Meng Chee, Binh Vu, and Van Khu Vu}]{hyperref}
\newtheorem{theorem}{Theorem}[section]
\newtheorem{lemma}[theorem]{Lemma}
\newtheorem{proposition}[theorem]{Proposition}
\newtheorem{corollary}[theorem]{Corollary}
\theoremstyle{definition}
\newtheorem{definition}[theorem]{Definition}
\numberwithin{equation}{section}
\numberwithin{table}{section}
\numberwithin{figure}{section}
\newcommand{\E}{\mathbb E}
\newcommand{\VT}{\mathrm{VT}}
\newcommand{\W}{\mathcal W}
\newcommand{\B}{\mathsf B}
\newcommand{\eps}{\varepsilon}
\newcommand{\bd}{\#}
\newcommand{\ind}[1]{\mathbf 1[#1]}
\newcommand{\cV}{\mathcal V}
\newcommand{\cU}{\mathcal U}
\newcommand{\cG}{\mathcal G}
\newcommand{\cK}{\mathcal K}
\newcommand{\sT}{\mathsf T}
\newcommand{\sJ}{\mathsf J}
\newcommand{\ns}{\bar\sigma}
\newcommand{\lb}{\underline\beta}
\newcommand{\be}{\mathbf e}
\newcommand{\bv}{\mathbf v}
\newcommand{\bx}{\mathbf x}
\newcommand{\by}{\mathbf y}
\newcommand{\ba}{\mathbf a}
\newcommand{\se}{\mathsf e}
\newcommand{\sd}{\mathsf d}
\newcommand{\Rs}{\mathbb R\langle\!\langle0,1\rangle\!\rangle}
\title{Varshamov--Tenengolts Codes Are Optimal\\ up to an Exponentially Small Factor}
\author{
Yeow Meng Chee\\[2pt]
\small Singapore University of Technology and Design\\
\small \texttt{ymchee@sutd.edu.sg}
\and Binh Vu\\[2pt]
\small VinUniversity, Hanoi, Vietnam\\
\small \texttt{binh.vn@vinuni.edu.vn}
\and Van Khu Vu\\[2pt]
\small VinUniversity, Hanoi, Vietnam\\
\small \texttt{khu.vv@vinuni.edu.vn}
}
\date{}
\begin{document}
\maketitle

\begin{abstract}
Let $A(n)$ be the largest size of a binary code of length $n$ that corrects a single deletion, and let $V_n$ be the size of the largest Varshamov--Tenengolts code of length $n$. Whether $A(n)=V_n$ for every $n$ is a long-standing open question. We study the relative gap $A(n)/V_n-1$. The best previous bound, due to Cullina and Kiyavash, is $A(n)/V_n-1\le26/n(n-1)$. We give a computation-free proof that $A(n)/V_n-1\le n(17/20)^n$ for every $n\ge1$. With computation, we prove that $A(n)/V_n-1=O(n\,(0.74104)^n)$. Both bounds are upper bounds on $\nu^*(n)/V_n-1$, where $\nu^*(n)\ge A(n)$ is the fractional matching number of the deletion hypergraph, from which the best previous upper bounds on $A(n)$ were obtained. We also prove the lower bound $\nu^*(n)/V_n-1\ge(0.726018)^{n+1}/6$ for every $n\ge100$, where a lower bound was not known before. Hence $\nu^*(n)/V_n-1$ decays exponentially with a base between $0.726018$ and $0.74104$. For the difference, these bounds give $A(n)-V_n=O((1.48208)^n)$, where $O(2^n/n^3)$ was known. We also prove that $\nu^*(n)-V_n<1$ if and only if $n\le6$ or $n=8$, which was known only among the lengths $n\le14$.
\end{abstract}

\section{Introduction}

A binary code of length $n$ corrects a single deletion if no two distinct codewords have a common subsequence of length $n-1$. Let $A(n)$ denote the largest size of such a code. Varshamov and Tenengolts~\cite{VT65} introduced the codes
\[
\VT_a(n)=\Bigl\{x\in\{0,1\}^n:\ \sum_{i=1}^n ix_i\equiv a\pmod{n+1}\Bigr\},\quad\text{for }0\le a\le n,
\]
and Levenshtein~\cite{Levenshtein66} showed that each of them corrects a single deletion and that $A(n)=(2^n/n)(1+o(1))$. The largest of these codes is $\VT_0(n)$~\cite{Varshamov65}, and we write $V_n=|\VT_0(n)|$. The $n+1$ codes $\VT_a(n)$ partition $\{0,1\}^n$, so $V_n\ge2^n/(n+1)$. Whether $A(n)=V_n$ for every $n$ is a long-standing open question~\cite{Sloane02}. The answer is affirmative for $n\le11$. The cases $n\le8$ are recorded by Sloane~\cite{Sloane02}, the case $n=9$ is due to Butenko et al.~\cite{Butenko09}, the case $n=10$ is due to Borchers (see Sloane~\cite{SloaneChallenge}), and the case $n=11$ is due to Nakasho et al.~\cite{Nakasho24}.

Levenshtein~\cite{Levenshtein02} proved that
\[
A(n)\le\frac{2^{n-1}}{r+1}+2\sum_{i=0}^{r-1}\binom{n-1}{i},\quad\text{for every integer $r$ with }0\le r\le n-1.
\]
The best upper bounds on $A(n)$ for general $n$ are obtained from fractional covers. For $x\in\{0,1\}^n$, the \emph{deletion ball} $D(x)$ is the set of words obtained from $x$ by deleting one symbol, so a code corrects a single deletion if and only if the deletion balls of its codewords are pairwise disjoint. Kulkarni and Kiyavash~\cite{KK13} observed that such a code is a matching in the hypergraph with vertex set $\{0,1\}^{n-1}$ whose edges are the deletion balls. Hence $A(n)$ is at most the fractional matching number $\nu^*(n)$ of this hypergraph. A \emph{fractional cover} is a function $w:\{0,1\}^{n-1}\to[0,\infty)$ such that $\sum_{y\in D(x)}w(y)\ge1$ for every $x\in\{0,1\}^n$, and $\nu^*(n)$ is at most $\sum_yw(y)$ for every fractional cover $w$. In this way, Kulkarni and Kiyavash obtained $A(n)\le(2^n-2)/(n-1)$, for $n\ge2$. Fazeli et al.~\cite{FVY15} improved the fractional cover, and Cullina and Kiyavash~\cite{CK16} obtained
\begin{equation}\label{eq:CK}
A(n)\le\frac{2^n}{n+1}\left(1+\frac{26}{n(n-1)}\right).
\end{equation}
Since $V_n\ge2^n/(n+1)$, the bound~\eqref{eq:CK} gives $A(n)/V_n-1\le26/n(n-1)$. For small lengths, No~\cite{No19} obtained $A(11)\le173$ and $A(12)\le320$ by mixed integer linear programming.

We compare $A(n)$ with $V_n$ by the \emph{relative gap} $A(n)/V_n-1$, and we compare $\nu^*(n)$ with $V_n$ by the \emph{fractional relative gap} $\nu^*(n)/V_n-1$. Since $V_n\le A(n)\le\nu^*(n)$, we have
\begin{equation}\label{eq:gaps}
0\le\frac{A(n)}{V_n}-1\le\frac{\nu^*(n)}{V_n}-1.
\end{equation}
The bounds of Kulkarni and Kiyavash~\cite{KK13}, Fazeli et al.~\cite{FVY15}, and Cullina and Kiyavash~\cite{CK16} are upper bounds on the fractional relative gap. In this paper, we give a computation-free proof that the fractional relative gap is at most $n(17/20)^n$. With computation, we reduce this bound to $O(n\,(0.74104)^n)$, and we prove that the fractional relative gap is at least $(0.726018)^{n+1}/6$ for $n\ge100$. By~\eqref{eq:gaps}, the Varshamov--Tenengolts codes are optimal up to an exponentially small factor, and the fractional relative gap decays exponentially with a base between $0.726018$ and $0.74104$, that is, the limit points of $(\nu^*(n)/V_n-1)^{1/n}$ lie between these two numbers.

\subsection{Main Results}

We give a computation-free proof of our first result.

\begin{theorem}\label{thm:closed}
For every $n\ge1$, we have
\[
\frac{\nu^*(n)}{V_n}-1\le n\Bigl(\frac{17}{20}\Bigr)^{n}.
\]
\end{theorem}

The bound of Theorem~\ref{thm:closed} is smaller than the bound $26/n(n-1)$ for every $n\ge54$, because the sequence $n^2(n-1)(17/20)^n$ is decreasing for $n\ge19$, and its value at $n=54$ is less than $26$. With computation, we prove our second result.

\begin{theorem}\label{thm:refined}
There is an absolute constant $C$ such that, for every $n\ge1$, we have
\[
\frac{\nu^*(n)}{V_n}-1\le Cn\,(0.74104)^n.
\]
\end{theorem}

A lower bound on the fractional relative gap was not known for general $n$. Our third result is such a bound.

\begin{theorem}\label{thm:lower}
For every $n\ge100$, we have
\[
\frac{\nu^*(n)}{V_n}-1\ge\frac16\,(0.726018)^{n+1}.
\]
\end{theorem}

By Theorems~\ref{thm:refined} and~\ref{thm:lower}, for every $n\ge100$, we have
\[
\frac16\,(0.726018)^{n+1}\le\frac{\nu^*(n)}{V_n}-1\le Cn\,(0.74104)^n.
\]

Our fourth result concerns the functions from which the lower bound is obtained. Call a function $f:\{0,1\}^m\to\mathbb R$ \emph{balanced} if, for every $y\in\{0,1\}^{m-1}$, the values of $f$ at the supersequences of $y$ of length $m$ sum to zero. For $N\ge2$, let
\[
\beta_N=\max\Bigl\{2^{-(N-1)}\sum_xf(x):\ f:\{0,1\}^{N-1}\to[-1,1]\text{ is balanced}\Bigr\}.
\]

\begin{theorem}\label{thm:growth}
The limit $\beta=\lim_{N\to\infty}\beta_N^{1/N}$ exists, and $\beta=\sup_{N\ge2}\beta_N^{1/N}$. Moreover,
\[
0.726018<\beta\le\liminf_{n\to\infty}\Bigl(\frac{\nu^*(n)}{V_n}-1\Bigr)^{1/n}\le\limsup_{n\to\infty}\Bigl(\frac{\nu^*(n)}{V_n}-1\Bigr)^{1/n}\le0.74104.
\]
\end{theorem}

The bounds on the fractional relative gap give bounds on the differences $A(n)-V_n$ and $\nu^*(n)-V_n$. The bound~\eqref{eq:CK} gives $A(n)-V_n=O(2^n/n^3)$. Kulkarni and Kiyavash~\cite{KK13} computed $\lfloor\nu^*(n)\rfloor$ for $n\le14$, and found that it equals $V_n$ for $n\le6$ and for $n=8$.

\begin{corollary}\label{cor:difference}
\begin{enumerate}
\item[(i)] We have $A(n)-V_n\le\nu^*(n)-V_n=O((1.48208)^n)$.
\item[(ii)] We have $\nu^*(n)-V_n=\Omega((1.452036)^n/n)$.
\item[(iii)] We have $\nu^*(n)-V_n<1$ if and only if $n\le6$ or $n=8$.
\end{enumerate}
\end{corollary}

Since $A(n)$ is an integer, the inequality $\nu^*(n)-V_n<1$ implies that $A(n)=V_n$.

Table~\ref{tab:compare} lists each result next to the best result known before.

\begin{table}[!ht]
\centering
\renewcommand{\arraystretch}{1.6}
\caption{The results of this paper and the best results known before.}\label{tab:compare}
\setlength{\tabcolsep}{16pt}
\begin{tabular}{@{}>{\raggedright\arraybackslash}p{0.22\textwidth}>{\raggedright\arraybackslash}p{0.27\textwidth}>{\raggedright\arraybackslash}p{0.36\textwidth}@{}}
\toprule
Quantity & Best result known before & This paper\\
\midrule
Upper bound on $A(n)/V_n-1$ and on $\nu^*(n)/V_n-1$ & $26/n(n-1)$~\cite{CK16} & $n(17/20)^n$ (Theorem~\ref{thm:closed}), and $O(n\,(0.74104)^n)$ (Theorem~\ref{thm:refined})\\
Lower bound on $\nu^*(n)/V_n-1$ & not known for general $n$ & $(0.726018)^{n+1}/6$, for $n\ge100$ (Theorem~\ref{thm:lower})\\
Base $\beta$ of the exponential decay of $\beta_N$ & not studied before & $0.726018<\beta\le0.74104$ (Theorem~\ref{thm:growth})\\
\midrule
Upper bound on $A(n)-V_n$ and on $\nu^*(n)-V_n$ & $O(2^n/n^3)$~\cite{CK16} & $O((1.48208)^n)$ (Corollary~\ref{cor:difference})\\
Lower bound on $\nu^*(n)-V_n$ & not known for general $n$ & $\Omega((1.452036)^n/n)$ (Corollary~\ref{cor:difference})\\
Lengths $n$ with $\nu^*(n)-V_n<1$ & $n\le6$ and $n=8$, among $n\le14$~\cite{KK13} & $n\le6$ and $n=8$, among all $n\ge1$ (Corollary~\ref{cor:difference})\\
\bottomrule
\end{tabular}
\end{table}

\subsection{Approach}

Let $\B$ be the \emph{ball-sum operator}, which maps a function $f$ on words to the function $x\mapsto\sum_{y\in D(x)}f(y)$. A fractional cover is then a function $w\ge0$ with $\B w\ge1$. We take $w=\int_0^t\exp(-\xi\B)1\,d\xi$, for which $\B w=1-\exp(-t\B)1$. For $t\le3/10$, we show that $\exp(-t\B)1$ is positive at every word, and adding it back gives a fractional cover $w$ for which $\sum_yw(y)$ is known in closed form. This proves Theorem~\ref{thm:closed}.

For larger $t$, the function $\exp(-t\B)1$ changes sign, and the cost of restoring nonnegative weights is controlled by its first and third absolute moments. Our first tool is a closed form for the generating function $F(t)=\sum_x(\exp(-t\B)1)(x)\,x$, which is a formal power series in the two noncommuting symbols $0$ and $1$. We prove that $F(t)=(\eps-Q)^{-1}\cV^{-1}$, where $\eps$ is the empty word, every coefficient of $Q$ at a word of length $i\ge1$ has absolute value $(t/2)^{i-1}(1-t/2i)/(i-1)!$, and every coefficient of $\cV$ at a word of length $i$ has absolute value $(t/2)^i/i!$. With this factorial decay, the two moments at $t=69/100$ are bounded by finite computations in exact arithmetic, and this proves Theorem~\ref{thm:refined}.

For Theorem~\ref{thm:lower}, we use that every balanced function $f:\{0,1\}^n\to[-1,1]$ gives $\nu^*(n)\ge(2^n/(n+1))\bigl(1+2^{-n}\sum_xf(x)\bigr)$. Our second tool builds balanced functions of every length from balanced functions of several lengths. Let $g_k:\{0,1\}^k\to\mathbb R$ be balanced, for $k$ in a finite set $\cK$, with $\sum_xg_k(x)\ge0$, and suppose that $\sum_{k\in\cK}|g_k(x_1\cdots x_k)|\le1$ for every word $x$ of length $\max\cK$. We prove that $\beta\ge\theta$, where $\theta$ is the positive solution of $\sum_{k\in\cK}2^{-k}\bigl(\sum_xg_k(x)\bigr)\theta^{-k-1}=1$. Eight functions of lengths $14$ to $21$ give $\beta>0.726018$.

The computations are described in Appendices~\ref{app:first}, \ref{app:third}, and~\ref{app:lower}. The programs and the data files are available in the repository \url{https://github.com/ymchee66/vt-codes}.

\section{Preliminaries and History Polynomials}

This section introduces the notation and the history polynomials $P_x(t)$.

\subsection{Notation and Terminology}

Let $\W$ be the set of all finite binary words, including the empty word $\eps$, and let $|x|$ denote the length of $x\in\W$. A \emph{run} of a word is a maximal sequence of consecutive equal symbols. A function on $\{0,1\}^m$ is identified with the function on $\W$ that vanishes at the words of other lengths, and $m$ is called its length. For a function $f$ of length $m$, we write $\|f\|_\infty$ for the largest absolute value of $f$. Throughout, $N=n+1$ and $L_n=2^n/N$.

The deletion ball $D(x)$ of an arbitrary word $x\in\W$ is defined as in the introduction, so that $D(\eps)=\emptyset$.

\begin{definition}\label{def:insball}
The \emph{insertion ball} of a word $y\in\W$ is $I(y)=\{x\in\W:\ y\in D(x)\}$.
\end{definition}

The next two lemmas describe the two balls and give $V_n$.

\begin{lemma}[Levenshtein~\cite{Levenshtein66}]\label{lem:balls}
Let $x,y\in\W$.
\begin{enumerate}
\item[(i)] The words obtained from $x$ by deleting the last symbol of one run are distinct, and they are the elements of $D(x)$. Hence $|D(x)|$ is the number of runs of $x$.
\item[(ii)] The words obtained from $y$ by inserting, before one symbol of $y$, the opposite symbol, and the two words obtained by appending one symbol to $y$, are distinct, and they are the elements of $I(y)$. Hence $|I(y)|=|y|+2$.
\end{enumerate}
\end{lemma}
\begin{lemma}[Varshamov~\cite{Varshamov65}, see also Sloane~\cite{Sloane02}]\label{lem:vtsize}
For every $n\ge1$, we have
\begin{equation}\label{eq:vtsize}
V_n=\frac1{2N}\sum_{\substack{j\mid N\\ j\ \mathrm{odd}}}\varphi(j)\,2^{N/j},
\end{equation}
where $\varphi$ is the Euler totient function.
\end{lemma}

The term with $j=1$ in~\eqref{eq:vtsize} is $L_n$, and every other odd divisor of $N$ is at least $3$. Since $\sum_{j\mid N}\varphi(j)=N$, we obtain
\begin{equation}\label{eq:delta}
0\le\frac{V_n}{L_n}-1\le N2^{-2N/3}.
\end{equation}

\subsection{Fractional Covers and Fractional Matchings}

Our upper bounds are fractional covers, and our lower bound is a fractional matching.

The ball-sum operator $\B$ maps a function $f:\W\to\mathbb R$ to the function $\B f:\W\to\mathbb R$ with $\B f(x)=\sum_{y\in D(x)}f(y)$.

\begin{definition}\label{def:load}
The \emph{load} of a function $g:\{0,1\}^m\to\mathbb R$, where $m\ge1$, is the function $\partial g:\{0,1\}^{m-1}\to\mathbb R$ with $\partial g(y)=\sum_{x\in I(y)}g(x)$.
\end{definition}

\begin{definition}\label{def:mass}
The \emph{mass} of a function $f:\{0,1\}^m\to\mathbb R$ is $\sigma(f)=\sum_{x\in\{0,1\}^m}f(x)$.
\end{definition}

In this notation, a fractional cover is a function $w:\{0,1\}^{n-1}\to[0,\infty)$ such that $\B w(x)\ge1$ for every $x\in\{0,1\}^n$.

\begin{definition}\label{def:matching}
A \emph{fractional matching} is a function $g:\{0,1\}^n\to[0,\infty)$ such that $\partial g(y)\le1$ for every $y\in\{0,1\}^{n-1}$.
\end{definition}

The fractional matching number $\nu^*(n)$ is the largest mass of a fractional matching. By the duality theorem of linear programming (see Schrijver~\cite{Schrijver86}), it equals the smallest mass of a fractional cover, that is,
\[
\nu^*(n)=\max_{\substack{g\ge0\\ \partial g\le1}}\sigma(g)=\min_{\substack{w\ge0\\ \B w\ge1}}\sigma(w),
\]
where $g$ ranges over the functions on $\{0,1\}^n$ and $w$ ranges over the functions on $\{0,1\}^{n-1}$. The indicator function of a code that corrects a single deletion is a fractional matching. Together with Lemma~\ref{lem:vtsize} and~\eqref{eq:delta}, this gives
\[
L_n\le V_n\le A(n)\le\nu^*(n).
\]
Our proofs bound $\nu^*(n)/L_n-1$. Since $V_n\ge L_n$, an upper bound on this quantity is an upper bound on the fractional relative gap, and~\eqref{eq:delta} converts a lower bound. For every function $w:\{0,1\}^{n-1}\to\mathbb R$, Lemma~\ref{lem:balls}(ii) gives
\begin{equation}\label{eq:sum}
\sum_{x\in\{0,1\}^n}\B w(x)=N\sigma(w).
\end{equation}

\subsection{History Polynomials}

The coefficients of the history polynomial of a word count its deletion histories.

\begin{definition}\label{def:delhist}
A \emph{deletion history} of length $j\ge0$ of a word $x\in\W$ is a sequence $x=x_0,x_1,\dots,x_j$ of words with $x_i\in D(x_{i-1})$ for $1\le i\le j$, that is, a saturated chain of length $j$ that descends from $x$ in the subsequence order on $\W$.
\end{definition}

By the definition of $\B$, the number of deletion histories of length $j$ of $x$ is $\B^j1(x)$. Since $\B f(x)$ depends only on the values of $f$ at words of length $|x|-1$, we have $\B^jf(x)=0$ for every function $f:\W\to\mathbb R$ and every $j>|x|$.

\begin{definition}\label{def:history}
The \emph{history polynomial} of a word $x\in\W$ is
\[
P_x(t)=\sum_{j=0}^{|x|}\frac{(-t)^j}{j!}\,\B^j1(x).
\]
\end{definition}

We write $P(t)$ for the function $x\mapsto P_x(t)$, so that $P(t)=\exp(-t\B)1$, and we write $X_m$ for a uniformly random word of length $m$.

\begin{lemma}\label{lem:Pbasic}
Let $x\in\W$, let $t,\zeta\ge0$, and let $m\ge0$. Then
\begin{align}
P_x(0)&=1\quad\text{and}\quad P_x'(t)=-\B P(t)(x),\label{eq:Pderiv}\\
\B\Bigl(\int_0^tP(\xi)\,d\xi\Bigr)(x)&=1-P_x(t),\label{eq:Pint}\\
P_x(t)&=\sum_{j=0}^{|x|}\frac{\zeta^j}{j!}\,\B^jP(t+\zeta)(x),\label{eq:Pshift}\\
\E\,P_{X_m}(t)&=\Bigl(1-\frac t2\Bigr)^{m+1}-\Bigl(-\frac t2\Bigr)^{m+1}.\label{eq:Pmean}
\end{align}
\end{lemma}

\begin{proof}
The identities~\eqref{eq:Pderiv}, \eqref{eq:Pint}, and~\eqref{eq:Pshift} follow from $P(t)=\exp(-t\B)1$, where every series terminates at each word. Repeated application of~\eqref{eq:sum} gives
\[
\sum_{|x|=m}\B^j1(x)=(m+1)m\cdots(m-j+2)\,2^{m-j},\quad\text{for }0\le j\le m.
\]
Hence $\E\,P_{X_m}(t)=\sum_{j=0}^m\binom{m+1}{j}(-t/2)^j$, which is~\eqref{eq:Pmean}.
\end{proof}

The next lemma turns the function $\int_0^tP(\xi)\,d\xi$ into a fractional cover. For a real number $a$, let $a^+=\max\{a,0\}$ and $a^-=\max\{-a,0\}$.

\begin{lemma}\label{lem:repair}
Let $n\ge1$ and $t\ge0$, and let $\psi(y)=\int_0^tP_y(\xi)\,d\xi$ for $y\in\{0,1\}^{n-1}$. Then the function
\[
w(y)=\psi(y)^++P_{y0}(t)^++P_{y1}(t)^+
\]
is a fractional cover, and
\begin{equation}\label{eq:repair}
\frac{\sigma(w)}{L_n}-1=n\,\E\,P_{X_n}(t)^++\E\,P_{X_n}(t)^-+\frac{N}{2}\,\E\,\psi(X_{n-1})^-\le n\,\E\,|P_{X_n}(t)|+\frac{N}{2}\,\E\,\psi(X_{n-1})^-.
\end{equation}
\end{lemma}

\begin{proof}
Let $x\in\{0,1\}^n$, and let $y$ be the word obtained from $x$ by deleting its last symbol. Then $y\in D(x)$ and $w(y)\ge\psi(y)^++P_x(t)^+$. By~\eqref{eq:Pint}, we obtain $\B w(x)\ge\B\psi(x)+P_x(t)^+=1-P_x(t)+P_x(t)^+\ge1$. By~\eqref{eq:sum} and~\eqref{eq:Pint}, we have $N\sigma(\psi)=2^n-\sum_{|x|=n}P_x(t)$. Since $\psi^+=\psi+\psi^-$, summing $w$ and dividing by $L_n$ gives~\eqref{eq:repair}.
\end{proof}

\section{A Computation-Free Exponential Upper Bound}

This section proves that $P_x(t)>0$ for every word $x$ and every $0\le t\le3/10$, and it deduces Theorem~\ref{thm:closed} from Lemma~\ref{lem:repair}.

\subsection{Deletion Histories}

We express $P_x(t)$ as a sum over sets of deleted positions. The symbol $\bd$ marks the end of a word and is different from $0$ and from $1$.

\begin{definition}\label{def:valid}
Let $u=u_1\cdots u_m\in\W$ and $b\in\{0,1,\bd\}$, and put $u_{m+1}=b$. An ordering of the positions $1,\dots,m$ is \emph{valid} for $u$ and $b$ if, when the positions are removed in this order, each position carries at its removal a symbol different from the symbol at the nearest position to its right that has not been removed. The position $m+1$ is never removed. We write $\alpha(u;b)$ for the fraction of the $m!$ orderings that are valid for $u$ and $b$.
\end{definition}

For a set $Z$ of positions and a maximal interval $J=\{i,i+1,\dots,j\}$ of $Z$, we write $x_J=x_i\cdots x_j$ and $J^+=j+1$.

\begin{lemma}\label{lem:expansion}
Let $x\in\W$ with $|x|=m$, and put $x_{m+1}=\bd$. Then
\begin{equation}\label{eq:expansion}
P_x(t)=\sum_{Z\subseteq\{1,\dots,m\}}\ \prod_{J}(-t)^{|J|}\,\alpha\bigl(x_J;x_{J^+}\bigr),
\end{equation}
where the product is over the maximal intervals $J$ of $Z$.
\end{lemma}

\begin{proof}
By Lemma~\ref{lem:balls}(i), each deletion can be performed by removing the last symbol of a run. The deletion histories of length $j$ of $x$ are then in bijection with the orderings of $j$ distinct positions of $x$ in which each removal satisfies the condition of Definition~\ref{def:valid}. Let $Z$ be the set of removed positions, and let $J$ be a maximal interval of $Z$. Since $J^+\notin Z$, the validity of the removals in $J$ depends only on the order of the positions of $J$. A uniformly random ordering of $Z$ restricts to independent uniformly random orderings of the maximal intervals of $Z$. Hence the number of such orderings with set $Z$ is $|Z|!\prod_J\alpha(x_J;x_{J^+})$, and~\eqref{eq:expansion} follows from Definition~\ref{def:history}.
\end{proof}

The proof of positivity uses the following properties of $\alpha$.

\begin{lemma}\label{lem:aprops}
Let $u=u_1\cdots u_m$ with $m\ge1$, and let $b\in\{0,1,\bd\}$.
\begin{enumerate}
\item[(i)] If $u_m=b$, then $\alpha(u;b)=0$.
\item[(ii)] We have $\alpha(u;b)\le\alpha(u_2\cdots u_m;b)$.
\item[(iii)] If $u_m\ne b$, then $\alpha(u;b)=1$ for $m=1$. If, moreover, $b\ne\bd$, then $\alpha(u;b)=1/2$ for $m=2$, and $\alpha(u;b)\le1/3$ for $m=3$.
\end{enumerate}
\end{lemma}

\begin{proof}
If $u_m=b$, then position $m$ cannot be removed, which proves (i). The removal of position $1$ does not affect the validity of the removals of the other positions, which proves (ii). For (iii), the case $m=1$ is immediate. Let $m=2$ and $b\in\{0,1\}$. If $u_1\ne b$, then the only valid ordering removes position $2$ first, and if $u_1=b$, then the only valid ordering removes position $1$ first. Let $m=3$. By complementation, we may take $b=0$, so that $u\in\{001,011,101,111\}$. These four words have $1$, $2$, $2$, and $1$ valid orderings, respectively, among the six orderings.
\end{proof}

\subsection{Positivity and the Proof of Theorem~\ref{thm:closed}}

The proof of the next theorem compares consecutive partial sums of~\eqref{eq:expansion}.

\begin{theorem}\label{thm:positive}
For every $x\in\W$ and every $0\le t\le3/10$, we have $0<P_x(t)\le1$.
\end{theorem}

\begin{proof}
Let $t=3/10$, let $|x|=m\ge1$, and put $x_{m+1}=\bd$. For $0\le j\le m$, let $\Pi_j$ be the sum in~\eqref{eq:expansion} restricted to the sets $Z\subseteq\{1,\dots,j\}$, and let $\Pi_{-1}=1$. Then $\Pi_0=1$ and $\Pi_m=P_x(t)$. Grouping the sets $Z\subseteq\{1,\dots,j\}$ by the maximal interval of $Z$ that contains $j$ gives
\[
\Pi_j=\Pi_{j-1}+\sum_{i=1}^{j}(-1)^i\tau_i,\quad\text{where }\tau_i=t^i\,\alpha(x_{j-i+1}\cdots x_j;x_{j+1})\,\Pi_{j-i-1}.
\]
We prove by induction on $j$ that
\begin{equation}\label{eq:half}
\Pi_j\ge\frac12\,\Pi_{j-1}>0,\quad\text{for }0\le j\le m-1.
\end{equation}
The case $j=0$ holds because $\Pi_0=\Pi_{-1}=1$. Let $1\le j\le m$, and assume~\eqref{eq:half} for all smaller indices. By Lemma~\ref{lem:aprops}(ii) and the induction hypothesis, we have $0\le\tau_{i+1}\le2t\,\tau_i$ for $1\le i\le j-1$. Since $2t<1$, the terms $\tau_i$ are nonincreasing in $i$. With $\tau_i=0$ for $i>j$, we obtain
\begin{equation}\label{eq:alt}
\Pi_j\ge\Pi_{j-1}-\tau_1\quad\text{and}\quad\Pi_j\ge\Pi_{j-1}-\tau_1+\tau_2-\tau_3.
\end{equation}

Let $j\le m-1$, so that $x_{j+1}\in\{0,1\}$. For $j=1$, we have $\Pi_1\ge1-t=7/10$. For $2\le j\le m-1$, we claim that
\begin{equation}\label{eq:three}
\Pi_j\ge\Pi_{j-1}-\frac{31}{100}\,\Pi_{j-2}+\frac{3}{100}\,\Pi_{j-3}.
\end{equation}
If $x_j=x_{j+1}$, then Lemma~\ref{lem:aprops}(i) gives $\Pi_j=\Pi_{j-1}$, and~\eqref{eq:three} follows from $\Pi_{j-2}\ge\Pi_{j-3}/2$. Otherwise, Lemma~\ref{lem:aprops}(iii) gives $\tau_1=t\,\Pi_{j-2}$ and $\tau_2=(t^2/2)\,\Pi_{j-3}$. It also gives $\tau_3\le(t^3/3)\,\Pi_{j-4}\le(2t^3/3)\,\Pi_{j-3}$ for $j\ge3$, and we have $\tau_3=0$ for $j=2$. The second inequality of~\eqref{eq:alt} now gives
\[
\Pi_j\ge\Pi_{j-1}-\frac{3}{10}\,\Pi_{j-2}+\frac{27}{1000}\,\Pi_{j-3},
\]
which implies~\eqref{eq:three} because $\Pi_{j-2}\ge\Pi_{j-3}/2$.

For $j\ge1$, let $\Lambda_j=\Pi_j-(7/10)\,\Pi_{j-1}+(1/10)\,\Pi_{j-2}$. Then $\Lambda_1=\Pi_1-6/10\ge1/10$, and~\eqref{eq:three} states that $\Lambda_j\ge(3/10)\Lambda_{j-1}$. Hence $\Lambda_j>0$, and
\[
\Pi_j\ge\frac7{10}\,\Pi_{j-1}-\frac1{10}\,\Pi_{j-2}\ge\frac12\,\Pi_{j-1}.
\]
This proves~\eqref{eq:half}. For $j=m$, the first inequality of~\eqref{eq:alt} and $\tau_1\le t\,\Pi_{m-2}\le2t\,\Pi_{m-1}$ give $P_x(t)\ge(1-2t)\,\Pi_{m-1}>0$. We also have $P_\eps(t)=1$.

Let $0\le t\le3/10$ and $\zeta=3/10-t$. In~\eqref{eq:Pshift}, every term is nonnegative and the term with $j=0$ is $P_x(3/10)>0$. Hence $P_x(t)>0$. By~\eqref{eq:Pderiv}, the polynomial $P_x$ is nonincreasing on this interval, so $P_x(t)\le P_x(0)=1$.
\end{proof}

\begin{proof}[Proof of Theorem~\ref{thm:closed}]
Let $t=3/10$. By Theorem~\ref{thm:positive}, we have $P_x(\xi)>0$ for every word $x$ and every $0\le\xi\le t$, so the negative parts in~\eqref{eq:repair} vanish. By~\eqref{eq:Pmean}, the fractional cover $w$ of Lemma~\ref{lem:repair} has mass
\[
\sigma(w)=L_n\left(1+n\Bigl(\frac{17}{20}\Bigr)^{n+1}-n\Bigl(-\frac{3}{20}\Bigr)^{n+1}\right).
\]
Since $(17/20)^{n+1}+(3/20)^{n+1}\le(17/20)^n$, we obtain $\nu^*(n)\le\sigma(w)\le L_n(1+n(17/20)^n)$, and the theorem follows from $L_n\le V_n$.
\end{proof}

\section{An Improved Upper Bound from a Generating Function}

This section proves Theorem~\ref{thm:refined} by applying Lemma~\ref{lem:repair} with $t=69/100$. The two means on the right-hand side of~\eqref{eq:repair} are bounded with a closed form for the generating function of the history polynomials.

\subsection{The Factorization of the Generating Function}

Let $\Rs$ denote the ring of formal power series in the two noncommuting symbols $0$ and $1$ with coefficients in $\mathbb R$. An element of $\Rs$ is a sum $\cG=\sum_{x\in\W}\cG_x\,x$ with $\cG_x\in\mathbb R$, and the product of two elements $\cG$ and $\cG'$ of $\Rs$ has the coefficients $(\cG\cG')_x=\sum_{uv=x}\cG_u\cG'_v$. The unit of $\Rs$ is the empty word $\eps$. For $\cG\in\Rs$, let $\cG_m=\sum_{|x|=m}\cG_x\,x$ denote the homogeneous component of $\cG$ of degree $m$. The sum and the difference of the two symbols are the series
\[
\se=\sum_{|x|=1}x\quad\text{and}\quad\sd=\sum_{|x|=1}(-1)^{x_1}x.
\]
The generating function of the history polynomials is the element
\[
F(t)=\sum_{x\in\W}P_x(t)\,x
\]
of $\Rs$.

We extend $\B$ to $\Rs$ by $(\B\cG)_x=\B f(x)$, where $f(x)=\cG_x$. Then $\B$ maps a word $y$ to the sum of the words of $I(y)$. Let $\mathcal D$ be the derivation of $\Rs$ that maps each symbol $b$ to the word $\bar bb$ of length $2$, where $\bar b$ is the symbol different from $b$. By Lemma~\ref{lem:balls}(ii), for every word $y$, we have
\begin{equation}\label{eq:Bder}
\B(y)=\mathcal D(y)+y\se.
\end{equation}
Let $\mathcal L$ be the derivation $\mathcal L(\cG)=2\mathcal D(\cG)-(\se\cG-\cG\se)$. A direct computation on the two symbols and~\eqref{eq:Bder} give
\begin{equation}\label{eq:Riccati}
\mathcal L(\se)=\se^2-\sd^2,\qquad\mathcal L(\sd)=0,\qquad\text{and}\qquad2\B(\cG)=\mathcal L(\cG)+\se\cG+\cG\se.
\end{equation}

\begin{theorem}\label{thm:factor}
Let $s=t/2$, and let $c=\cosh(s\sd)$ and $h=\sinh(s\sd)/\sd$, that is,
\[
c=\sum_{i\ge0}\frac{s^{2i}}{(2i)!}\,\sd^{2i}\quad\text{and}\quad h=\sum_{i\ge0}\frac{s^{2i+1}}{(2i+1)!}\,\sd^{2i},\quad\text{where }\sd^0=\eps.
\]
Then
\begin{equation}\label{eq:factor}
F(t)=\bigl(c-\sd^2h+(h-c)\se\bigr)^{-1}(c+\se h)^{-1}.
\end{equation}
Let $Q=\eps-c+\sd^2h+(c-h)\se$ and $\cV=c+\se h$, so that $F(t)=(\eps-Q)^{-1}\cV^{-1}$. Then, for $i\ge1$, the homogeneous component of $Q$ of degree $i$ is
\begin{equation}\label{eq:coeffs}
Q_i=\begin{cases}a_i\,\sd^i,&\text{if $i$ is even},\\ a_i\,\sd^{i-1}\se,&\text{if $i$ is odd},\end{cases}
\qquad\text{where }a_i=\frac{s^{i-1}}{(i-1)!}\Bigl(1-\frac si\Bigr).
\end{equation}
\end{theorem}

\begin{proof}
All operators below raise the degree or preserve it, so every identity can be checked degree by degree. Since $\mathcal L$ is a derivation with $\mathcal L(\sd)=0$, the map $\exp(-s\mathcal L)$ is an algebra homomorphism that maps $\sd$ to $\sd$. Let $Y=\exp(-s\mathcal L)(\se)$. By~\eqref{eq:Riccati}, the series $Y$ is the solution of
\begin{equation}\label{eq:Yode}
\frac{dY}{ds}=\sd^2-Y^2,\quad\text{with }Y=\se\text{ at }s=0.
\end{equation}
Let $\cU=c+h\se$. Differentiation in $s$ gives $dc/ds=\sd^2h$ and $dh/ds=c$, and $c$ and $h$ commute with $\sd^2$. Using $c^2-\sd^2h^2=\eps$, one checks that $Y=(c\se+\sd^2h)\,\cU^{-1}$ satisfies~\eqref{eq:Yode}, and that
\begin{equation}\label{eq:UV}
\frac{d\cU}{ds}=Y\cU\quad\text{and}\quad\frac{d\cV}{ds}=\cV Y.
\end{equation}

For $\cG\in\Rs$, let $\sT_s(\cG)=\cU^{-1}\exp(-s\mathcal L)(\cG)\,\cV^{-1}$. Since $\exp(-s\mathcal L)$ is a homomorphism that maps $\se$ to $Y$, the identities~\eqref{eq:UV} and~\eqref{eq:Riccati} give
\[
\frac{d}{ds}\sT_s(\cG)=-\sT_s\bigl(\mathcal L(\cG)+\se\cG+\cG\se\bigr)=-\sT_s(2\B\cG),\quad\text{with }\sT_0(\cG)=\cG.
\]
Hence $\sT_s=\exp(-2s\B)$. The series with all coefficients equal to $1$ is $(\eps-\se)^{-1}$, so
\[
F(2s)=\cU^{-1}(\eps-Y)^{-1}\cV^{-1}=\bigl(\cU-c\se-\sd^2h\bigr)^{-1}\cV^{-1},
\]
which is~\eqref{eq:factor}. Expanding $c$ and $h$ gives~\eqref{eq:coeffs}.
\end{proof}

For $0<s<1$, the coefficients $a_i$ are positive and their sum is $1$, because $a_i=s^{i-1}/(i-1)!-s^i/i!$. For every $i\ge1$, we have
\begin{equation}\label{eq:ratio}
\frac{a_{i+1}}{a_i}\le\frac{s}{i-s}.
\end{equation}

\subsection{Norms of Series and a Signed Recurrence}

We measure series by weighted sums of the moments of their coefficients. For $p\ge1$, $z>0$, and $\cG\in\Rs$, let
\[
\|\cG_m\|_p=\Bigl(2^{-m}\sum_{|x|=m}|\cG_x|^p\Bigr)^{1/p}\quad\text{and}\quad\|\cG\|_{p,z}=\sum_{m\ge0}z^m\,\|\cG_m\|_p.
\]
Thus $\|F(t)_m\|_p^p=\E\,|P_{X_m}(t)|^p$. A uniformly random word of length $m$ is the concatenation of two independent uniformly random words of lengths $j$ and $m-j$. Together with the Minkowski inequality, this gives
\begin{equation}\label{eq:submult}
\|\cG\cG'\|_{p,z}\le\|\cG\|_{p,z}\,\|\cG'\|_{p,z}.
\end{equation}

Let $0<s<1$. By~\eqref{eq:coeffs}, every coefficient of $Q_i$ has absolute value $a_i$, so $\|Q_i\|_p=a_i$. In the same way, every coefficient of $\cV_m$ has absolute value $s^m/m!$, so $\|\cV-\eps\|_{p,z}=\exp(sz)-1$. If $sz<1/2$, then $\|\cV-\eps\|_{p,z}<1$, and the geometric series and~\eqref{eq:submult} give $\|\cV^{-1}\|_{p,z}<\infty$.

Let $S=(\eps-Q)^{-1}$. For a word $x=x_1\cdots x_m$, let $\eta_j=(-1)^{x_j}$ and $T_m=\eta_1\cdots\eta_m\,S_x$. By $S=\eps+SQ$ and~\eqref{eq:coeffs}, we have $T_0=1$ and
\begin{equation}\label{eq:recurrence}
T_m=\sum_{\substack{1\le i\le m\\ i\ \mathrm{even}}}a_i\,T_{m-i}+\eta_m\sum_{\substack{1\le i\le m\\ i\ \mathrm{odd}}}a_i\,T_{m-i},\quad\text{for }m\ge1,
\end{equation}
where $T_{m-i}$ is formed from the word $x_1\cdots x_{m-i}$. For a uniformly random word, the signs $\eta_1,\dots,\eta_m$ are independent and uniform, and $\|S_m\|_p^p=\E\,|T_m|^p$.

\subsection{The First Moment}

We bound the first moment at $t=69/100$ by comparing $S$ with the series obtained by truncating $Q$ at degree $6$.

\begin{lemma}\label{lem:first}
There is a constant $C_1$ such that, for every $m\ge0$, we have
\[
\E\,|P_{X_m}(69/100)|\le C_1\,(0.74104)^m.
\]
\end{lemma}

\begin{proof}
Let $s=69/200$ and $z=12500/9263$, so that $1/z=0.74104$. Let $\hat a_i=2^{-40}\lfloor2^{40}a_i\rfloor$ for $1\le i\le6$, and let $\hat a_i=0$ for $i\ge7$. Let $\hat Q$ be the series defined by~\eqref{eq:coeffs} with $\hat a_i$ in place of $a_i$, and let $\hat S=(\eps-\hat Q)^{-1}$. In Appendix~\ref{app:first}, we prove that
\begin{equation}\label{eq:truncated}
\|\hat S_m\|_1\le C_0\,\rho^m\quad\text{for every }m\ge0,\qquad\text{where }C_0=\frac{1033}{1000}\text{ and }\rho=\frac{37051089}{50000000}.
\end{equation}
By~\eqref{eq:ratio}, we have
\[
\|Q-\hat Q\|_{1,z}\le\varkappa,\quad\text{where }\varkappa=2^{-40}\sum_{i=1}^6z^i+\frac{z^7a_7}{1-zs/(7-s)}.
\]
All these constants are rational numbers, and direct evaluation gives
\begin{equation}\label{eq:tailcert}
\rho z<1,\qquad\frac{C_0\,\varkappa}{1-\rho z}<\frac{83}{100},\qquad\text{and}\qquad sz<\frac12.
\end{equation}
By~\eqref{eq:truncated}, we have $\|\hat S\|_{1,z}\le C_0/(1-\rho z)$. Since
\[
\eps-Q=(\eps-\hat Q)\bigl(\eps-\hat S\,(Q-\hat Q)\bigr),
\]
the inequalities~\eqref{eq:submult} and~\eqref{eq:tailcert} and the geometric series give $\|S\|_{1,z}<\infty$. Since $sz<1/2$, we also have $\|\cV^{-1}\|_{1,z}<\infty$. By~\eqref{eq:factor} and~\eqref{eq:submult}, we obtain $\|F(69/100)\|_{1,z}<\infty$, which proves the lemma with $C_1=\|F(69/100)\|_{1,z}$.
\end{proof}

\subsection{The Third Moment and the Proof of Theorem~\ref{thm:refined}}

The third moment is bounded for $3/10\le t\le69/100$ by a truncation of $S$. Let $k\ge0$, let $H=\sum_{j=0}^kS_j$, and let $R=\eps-H(\eps-Q)$. Since $S(\eps-Q)=\eps$, we have
\begin{equation}\label{eq:R}
R_m=0\ \text{ for }m\le k,\quad\text{and}\quad R_m=\sum_{j=0}^kS_j\,Q_{m-j}\ \text{ for }m>k.
\end{equation}
Let $K>k$ and $z>0$ with $zs/(K+1-k-s)<1$. By~\eqref{eq:R}, \eqref{eq:submult}, and~\eqref{eq:ratio}, we have
\begin{equation}\label{eq:Rbound}
\|R\|_{p,z}\le\sum_{m=k+1}^Kz^m\,\|R_m\|_p+\sum_{j=0}^k\|S_j\|_p\,\frac{z^{K+1}a_{K+1-j}}{1-zs/(K+1-j-s)}.
\end{equation}
If the right-hand side of~\eqref{eq:Rbound} is less than $1$, then $S=(\eps-R)^{-1}H$ satisfies $\|S\|_{p,z}<\infty$. If, moreover, $sz<1/2$, then $\|F(2s)\|_{p,z}<\infty$.

\begin{lemma}\label{lem:third}
There is a constant $C_3$ such that, for every $m\ge0$ and every $3/10\le t\le69/100$, we have
\[
\bigl(\E\,|P_{X_m}(t)|^3\bigr)^{1/3}\le C_3\,(0.903)^m.
\]
\end{lemma}

\begin{proof}
Let $p=3$, $k=12$, $K=20$, and $z=200/179$. In Appendix~\ref{app:third}, we show that the right-hand side of~\eqref{eq:Rbound} is less than $23/25$ for each of the $39$ values $s=i/200$ with $31\le i\le69$. Each of these values satisfies $sz<1/2$. Hence there is a constant $C'$ such that
\begin{equation}\label{eq:grid3}
\|F(i/100)_m\|_3\le C'\Bigl(\frac{179}{200}\Bigr)^m,\quad\text{for }31\le i\le69\text{ and }m\ge0.
\end{equation}

Let $3/10\le t\le69/100$, and let $31\le i\le69$ be such that $\zeta=i/100-t$ satisfies $0\le\zeta\le1/100$. Let $f$ be a function on $\{0,1\}^{m-1}$. Since $|D(x)|\le m$ for $|x|=m$, the H\"older inequality and Lemma~\ref{lem:balls}(ii) give
\[
2^{-m}\sum_{|x|=m}|\B f(x)|^3\le\frac12\,m^2(m+1)\,2^{-(m-1)}\sum_{|y|=m-1}|f(y)|^3.
\]
Hence the third moments at lengths $m$ and $m-1$ satisfy $\|\B f\|_3\le(m+1)\,2^{-1/3}\,\|f\|_3$. By~\eqref{eq:Pshift} and~\eqref{eq:grid3}, we obtain
\[
\|F(t)_m\|_3\le C'\sum_{j=0}^{m}\binom{m+1}{j}\bigl(\zeta\,2^{-1/3}\bigr)^j\Bigl(\frac{179}{200}\Bigr)^{m-j}\le\frac{200\,C'}{179}\Bigl(\frac{179}{200}+\zeta\,2^{-1/3}\Bigr)^{m+1}.
\]
Since $179/200+2^{-1/3}/100<0.903$, this proves the lemma.
\end{proof}

\begin{proof}[Proof of Theorem~\ref{thm:refined}]
Let $t_0=3/10$ and $t_1=69/100$, and let $\psi$ and $w$ be as in Lemma~\ref{lem:repair} with $t=t_1$. Let $|y|=m$. By Theorem~\ref{thm:positive} and~\eqref{eq:Pderiv}, we have $P_y'(\xi)\ge-m$ for $0\le\xi\le t_0$. Hence
\[
\int_0^{t_0}P_y(\xi)\,d\xi\ge\int_0^{1/4(m+1)}(1-m\xi)\,d\xi\ge\frac{3}{16(m+1)}.
\]
Let $\Upsilon_y=\int_{t_0}^{t_1}|P_y(\xi)|\,d\xi$. If $\psi(y)<0$, then $\Upsilon_y\ge3/16(m+1)$ and $\psi(y)^-\le\Upsilon_y$. Hence, for every $y$, we have
\[
\psi(y)^-\le\Bigl(\frac{16(m+1)}{3}\Bigr)^2\Upsilon_y^3.
\]
The Minkowski inequality for integrals and Lemma~\ref{lem:third} give $(\E\,\Upsilon_{X_m}^3)^{1/3}\le(t_1-t_0)\,C_3\,(0.903)^m$. We substitute this bound with $m=n-1$, and the bound of Lemma~\ref{lem:first} with $m=n$, into~\eqref{eq:repair}. This gives
\[
\frac{\nu^*(n)}{L_n}-1\le C_1\,n\,(0.74104)^n+O\bigl(n^3(0.903)^{3n}\bigr).
\]
Since $(0.903)^3<0.74104$, the second term is $O(n\,(0.74104)^n)$. Since $L_n\le V_n$, the theorem follows.
\end{proof}

\section{Balanced Functions and Exponential Lower Bounds}

This section proves Theorems~\ref{thm:lower} and~\ref{thm:growth} and Corollary~\ref{cor:difference} by constructing fractional matchings whose mass exceeds $V_n$.

\subsection{Balanced Functions and the Separated Product}

In the notation of Definition~\ref{def:load}, a function $f$ of length $m\ge1$ is balanced if and only if $\partial f=0$.

\begin{definition}\label{def:nmass}
The \emph{normalized mass} of a function $f:\{0,1\}^m\to\mathbb R$ is $\ns(f)=2^{-m}\sigma(f)$.
\end{definition}

With this notation, $\beta_N$ is the maximum of $\ns(f)$ over the balanced functions $f$ of length $N-1$ with $\|f\|_\infty\le1$, and $\beta_N\ge0$ because the zero function is balanced. Let $f$ be a balanced function of length $n$ with $\|f\|_\infty\le1$. Then $(1+f)/N$ is nonnegative, and by Lemma~\ref{lem:balls}(ii) its load is $1$ at every word, so it is a fractional matching of mass $L_n(1+\ns(f))$. Hence
\begin{equation}\label{eq:betanu}
\frac{\nu^*(n)}{L_n}-1\ge\beta_N.
\end{equation}

\begin{definition}\label{def:star}
Let $f$ and $g$ be functions of lengths $i\ge1$ and $j\ge1$. Their \emph{separated product} is the function $f\star g$ of length $i+j+1$ with
\[
(f\star g)(ubv)=f(u)\,g(v),\quad\text{for }u\in\{0,1\}^i,\ b\in\{0,1\},\text{ and }v\in\{0,1\}^j.
\]
\end{definition}

The separated product is associative, and it satisfies $\|f\star g\|_\infty=\|f\|_\infty\|g\|_\infty$ and $\ns(f\star g)=\ns(f)\,\ns(g)$. We identify a function $f$ of length $m$ with the element $\sum_{|x|=m}f(x)\,x$ of $\Rs$, which is homogeneous of degree $m$. The load then extends to the linear map $\partial$ on $\Rs$ with $\partial(x)=\sum_{y\in D(x)}y$ for every word $x$.

\begin{lemma}\label{lem:product}
The separated product of two balanced functions is balanced.
\end{lemma}

\begin{proof}
Let $u=u_1\cdots u_i$ and $v=v_1\cdots v_j$ be nonempty words, and let $b\in\{0,1\}$. The words of $D(ubv)$ are the words $u'bv$ with $u'\in D(u)$, the words $ubv'$ with $v'\in D(v)$, and the word $uv$. A word $u'bv$ equals a word $ubv'$ only if both are equal to $uv$. The word $uv$ has the form $u'bv$ if and only if $u_i=b$, and it has the form $ubv'$ if and only if $v_1=b$. Hence
\[
\partial(ubv)=(\partial u)\,bv+ub\,(\partial v)+\bigl(1-\ind{u_i=b}-\ind{v_1=b}\bigr)\,uv.
\]
The sum of the last coefficient over $b\in\{0,1\}$ is $0$. Hence $\partial(f\star g)=0$ whenever $\partial f=0$ and $\partial g=0$.
\end{proof}

By Lemma~\ref{lem:product}, for all $N,N'\ge2$, we have
\begin{equation}\label{eq:supermult}
\beta_{N+N'}\ge\beta_N\,\beta_{N'}.
\end{equation}
The functions of the next lemma make $\beta_N$ positive for every $N\ge14$.

\begin{lemma}\label{lem:small}
For each $m\in\{2,7,8\}$, there is a balanced function $f_m$ of length $m$ with $\|f_m\|_\infty\le1$, such that $\sigma(f_2)=1$, $\sigma(f_7)=4$, and $\sigma(f_8)=7$. Consequently, $\beta_3\ge1/4$, $\beta_8\ge1/32$, and $\beta_9\ge7/256$.
\end{lemma}

\begin{proof}
Let $f_2(00)=f_2(11)=1$, $f_2(01)=-1$, and $f_2(10)=0$. The loads of $f_2$ at the words $0$ and $1$ are $f_2(00)+f_2(01)+f_2(10)=0$ and $f_2(01)+f_2(10)+f_2(11)=0$. The functions $f_7$ and $f_8$ are given by Tables~\ref{tab:f7} and~\ref{tab:f8} in Appendix~\ref{app:lower}.
\end{proof}

The first statement of Theorem~\ref{thm:growth} follows from the argument of Fekete~\cite{Fekete23} for supermultiplicative sequences, adapted to allow $\beta_N=0$ for small $N$.

\begin{proof}[Proof of the first statement of Theorem~\ref{thm:growth}]
Every integer $N\ge14$ is a sum of copies of $3$ and $8$, so~\eqref{eq:supermult} and Lemma~\ref{lem:small} give $\beta_N>0$ for $N\ge14$. Let $N'\ge2$ with $\beta_{N'}>0$. Every $N\ge N'+14$ can be written as $N=iN'+j$ with integers $i\ge1$ and $14\le j<N'+14$, and~\eqref{eq:supermult} gives $\beta_N\ge\beta_{N'}^{i}\,\beta_j$. Since $i/N\to1/N'$ as $N\to\infty$ and $\beta_j$ takes finitely many positive values, we obtain $\liminf_{N\to\infty}\beta_N^{1/N}\ge\beta_{N'}^{1/N'}$. Taking the supremum over $N'$ gives $\liminf_{N\to\infty}\beta_N^{1/N}\ge\sup_{N\ge2}\beta_N^{1/N}$, and the reverse inequality for the limit superior is immediate.
\end{proof}

\subsection{A Renewal Construction and the Proof of Theorem~\ref{thm:growth}}

By~\eqref{eq:supermult}, one balanced function $f$ of length $m$ with $\|f\|_\infty\le1$ gives $\beta\ge\ns(f)^{1/(m+1)}$. We obtain larger lower bounds on $\beta$ by combining balanced functions of several lengths, whose values are constrained jointly.

\begin{theorem}\label{thm:renewal}
Let $\cK$ be a finite nonempty set of positive integers, let $M=\max\cK$, and let $g_k$ be a balanced function of length $k$ for each $k\in\cK$. Suppose that, for every $x\in\{0,1\}^M$, we have
\begin{equation}\label{eq:prefix}
\sum_{k\in\cK}|g_k(x_1\cdots x_k)|\le1.
\end{equation}
Suppose also that $\ns(g_k)\ge0$ for every $k\in\cK$, and that $\ns(g_k)>0$ for some $k\in\cK$. Then $\beta\ge\theta$, where $\theta$ is the unique positive solution of
\begin{equation}\label{eq:renewal}
\sum_{k\in\cK}\ns(g_k)\,\theta^{-k-1}=1.
\end{equation}
\end{theorem}

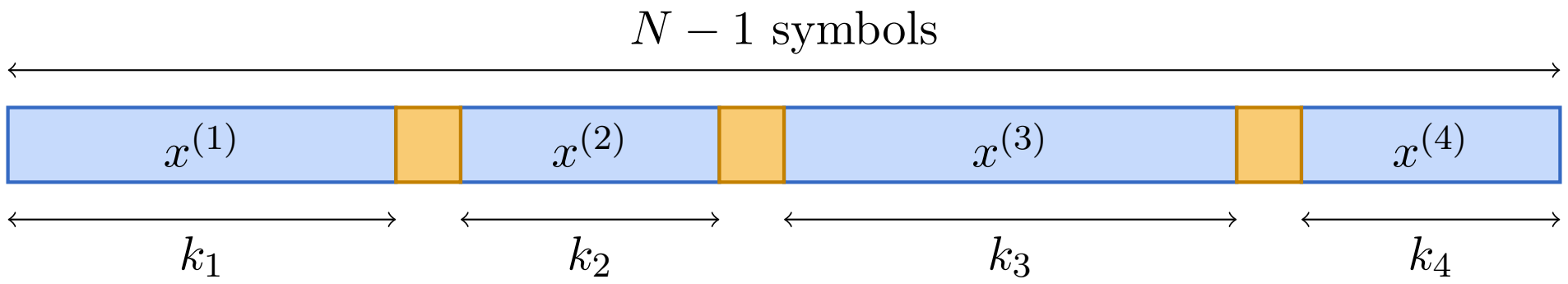
\begin{figure}[ht]
\centering
\begin{tikzpicture}[x=0.52cm,y=0.6cm]
\definecolor{blk}{RGB}{66,133,244}
\definecolor{sep}{RGB}{244,160,0}
\foreach \a/\b/\lab in {0/6/{$x^{(1)}$},7/11/{$x^{(2)}$},12/19/{$x^{(3)}$},20/24/{$x^{(4)}$}}{
  \fill[blk!30] (\a,0) rectangle (\b,1);
  \draw[blk!80!black,thick] (\a,0) rectangle (\b,1);
  \node at ({(\a+\b)/2},0.5) {\lab};
}
\foreach \a in {6,11,19}{
  \fill[sep!55] (\a,0) rectangle (\a+1,1);
  \draw[sep!80!black,thick] (\a,0) rectangle (\a+1,1);
}
\draw[<->] (0,-0.5) -- node[below] {$k_1$} (6,-0.5);
\draw[<->] (7,-0.5) -- node[below] {$k_2$} (11,-0.5);
\draw[<->] (12,-0.5) -- node[below] {$k_3$} (19,-0.5);
\draw[<->] (20,-0.5) -- node[below] {$k_4$} (24,-0.5);
\draw[<->] (0,1.5) -- node[above] {$N-1$ symbols} (24,1.5);
\end{tikzpicture}
\caption{One term of $\Phi_N(x)$. The word $x$ of length $N-1$ is cut into blocks $x^{(1)},\dots,x^{(a)}$ of lengths $k_1,\dots,k_a\in\cK$ (blue), with one symbol between two consecutive blocks (orange), and the term is $\prod_ig_{k_i}(x^{(i)})$. Here $a=4$ and $N=\sum_{i=1}^4(k_i+1)$.}\label{fig:renewal}
\end{figure}

\begin{proof}
For $N\ge2$, we define a function $\Phi_N$ of length $N-1$ by recursion on $N$. Let
\begin{equation}\label{eq:Phi}
\Phi_N=\ind{N-1\in\cK}\,g_{N-1}+\sum_{\substack{k\in\cK\\ k\le N-3}}g_k\star\Phi_{N-k-1},
\end{equation}
where the first term is absent if $N-1\notin\cK$. Unfolding the recursion gives
\[
\Phi_N(x)=\sum_{k_1,\dots,k_a}\ \prod_{i=1}^{a}g_{k_i}\bigl(x^{(i)}\bigr),
\]
where the sum is over all sequences $k_1,\dots,k_a$ of elements of $\cK$ with $\sum_{i=1}^a(k_i+1)=N$, and where $x^{(1)},\dots,x^{(a)}$ are consecutive blocks of $x$ of lengths $k_1,\dots,k_a$, with one symbol of $x$ between two consecutive blocks (Figure~\ref{fig:renewal}).

By Lemma~\ref{lem:product}, every $\Phi_N$ is balanced. We prove by induction on $N$ that $\|\Phi_N\|_\infty\le1$. Let $x\in\{0,1\}^{N-1}$. By~\eqref{eq:Phi} and the induction hypothesis, we have $|\Phi_N(x)|\le\sum_{k\in\cK,\ k\le N-1}|g_k(x_1\cdots x_k)|$. The right-hand side is at most the left-hand side of~\eqref{eq:prefix} at a word of length $M$ that has $x$ as a prefix or is a prefix of $x$. Hence $|\Phi_N(x)|\le1$.

Let $\mu_0=1$, $\mu_1=0$, and $\mu_N=\ns(\Phi_N)$ for $N\ge2$. Since the normalized mass is multiplicative for the separated product,~\eqref{eq:Phi} gives $\mu_N=\sum_{k\in\cK,\ k+1\le N}\ns(g_k)\,\mu_{N-k-1}$ for $N\ge1$. Hence
\[
\sum_{N\ge0}\mu_N\,z^N=\Bigl(1-\sum_{k\in\cK}\ns(g_k)\,z^{k+1}\Bigr)^{-1}.
\]
The polynomial $\sum_{k\in\cK}\ns(g_k)\,z^{k+1}$ has nonnegative coefficients and takes the value $1$ at $z=1/\theta$. Hence its absolute value is less than $1$ for $|z|<1/\theta$, and the radius of convergence of the series is $1/\theta$. Therefore $\limsup_{N\to\infty}\mu_N^{1/N}=\theta$. Since $\beta_N\ge\mu_N$ for $N\ge2$, we obtain $\beta\ge\theta$.
\end{proof}

\begin{lemma}\label{lem:renewalcert}
Let $\cK=\{14,15,\dots,21\}$. There are balanced functions $g_k$ of length $k$, for $k\in\cK$, that satisfy~\eqref{eq:prefix}, such that $\ns(g_k)\ge0$ for every $k\in\cK$ and
\begin{equation}\label{eq:strictrenewal}
\sum_{k=14}^{21}\ns(g_k)\,(0.726018)^{-k-1}>1.0000101.
\end{equation}
\end{lemma}

\begin{proof}
The functions $g_k$ are defined in Appendix~\ref{app:lower}, which also describes the computation of their loads, of the left-hand side of~\eqref{eq:prefix}, and of their masses with integers. Table~\ref{tab:masses} lists their normalized masses.
\end{proof}

\begin{table}[ht]
\centering
\renewcommand{\arraystretch}{1.35}
\caption{The normalized masses of the functions $g_k$ of Lemma~\ref{lem:renewalcert}, rounded to twelve decimal places.}\label{tab:masses}
\begin{tabular}{cc@{\qquad\qquad}cc}
\toprule
$k$ & $\ns(g_k)$ & $k$ & $\ns(g_k)$\\
\midrule
$14$ & $0.000019650597$ & $18$ & $0.000784224872$\\
$15$ & $0.000330102959$ & $19$ & $0.000272442268$\\
$16$ & $0.000554779957$ & $20$ & $0.000000067101$\\
$17$ & $0.000955247879$ & $21$ & $0.000001156255$\\
\bottomrule
\end{tabular}
\end{table}

\begin{proof}[Proof of the remaining statements of Theorem~\ref{thm:growth}]
By~\eqref{eq:strictrenewal}, the left-hand side of~\eqref{eq:renewal} is greater than $1$ at $\theta=0.726018$. Since it is decreasing in $\theta$, Theorem~\ref{thm:renewal} gives $\beta>0.726018$. By~\eqref{eq:delta} and~\eqref{eq:betanu}, we have
\begin{equation}\label{eq:LtoV}
\frac{\nu^*(n)}{V_n}-1\ge\frac{\beta_N-N2^{-2N/3}}{1+N2^{-2N/3}}.
\end{equation}
Since $\beta>2^{-2/3}$, the term $N2^{-2N/3}$ is $o(\beta_N)$, and we obtain $\liminf_{n\to\infty}(\nu^*(n)/V_n-1)^{1/n}\ge\beta$. The upper bound $0.74104$ follows from Theorem~\ref{thm:refined}.
\end{proof}

\subsection{Proofs of Theorem~\ref{thm:lower} and Corollary~\ref{cor:difference}}

The constructions of this section also give lower bounds on $\beta_N$ for each $N$. Let $g_{14},\dots,g_{21}$ be the functions of Lemma~\ref{lem:renewalcert}. Let $\lb_0=1$, let $\lb_1=0$, let $\lb_j=0$ for $j<0$, and for $N\ge2$ let
\begin{equation}\label{eq:dp}
\lb_N=\max\Bigl\{\frac{\lb_{N-3}}4,\ \frac{\lb_{N-8}}{32},\ \frac{7\,\lb_{N-9}}{256},\ \sum_{k=14}^{21}\ns(g_k)\,\lb_{N-k-1}\Bigr\}.
\end{equation}
We have $\lb_N\le\beta_N$ for every $N\ge2$, because, by induction on $N$, there is a balanced function $f$ of length $N-1$ with $\|f\|_\infty\le1$ and $\ns(f)=\lb_N$. For the first three terms of~\eqref{eq:dp}, it is the separated product of $f_2$, $f_7$, or $f_8$ with the function for a smaller index, or one of these three functions. For the fourth term, it is defined as $\Phi_N$ in~\eqref{eq:Phi}, with the functions for the smaller indices in place of $\Phi_{N-k-1}$, and it satisfies $\|f\|_\infty\le1$ by~\eqref{eq:prefix}.

\begin{proof}[Proof of Theorem~\ref{thm:lower}]
The numbers $\lb_N$ are rational, and evaluating~\eqref{eq:dp} gives
\begin{equation}\label{eq:seeds}
\lb_N\ge\frac9{50}\,(0.726018)^N,\quad\text{for }80\le N\le101.
\end{equation}
Let $N\ge102$, and assume that the inequality in~\eqref{eq:seeds} holds for all indices from $80$ to $N-1$. The indices $N-k-1$ with $14\le k\le21$ are at least $80$, so the fourth term of~\eqref{eq:dp} and~\eqref{eq:strictrenewal} give the inequality for $N$. Hence it holds for every $N\ge80$.

Let $N\ge101$. Then $N2^{-2N/3}<N(63/100)^N<(0.726018)^N/1000$, where the second inequality holds for $N=101$ and the ratio of its two sides is decreasing in $N$. By~\eqref{eq:LtoV}, we obtain
\[
\frac{\nu^*(n)}{V_n}-1\ge\frac{(9/50-1/1000)\,(0.726018)^N}{1+(0.726018)^N/1000}>\frac16\,(0.726018)^N.
\]
\end{proof}

\begin{proof}[Proof of Corollary~\ref{cor:difference}]
By~\eqref{eq:delta}, we have $2^n/N\le V_n\le2^{n+1}/N$. Hence Theorem~\ref{thm:refined} gives $\nu^*(n)-V_n\le2C\,(1.48208)^n$, and Theorem~\ref{thm:lower} gives $\nu^*(n)-V_n\ge2^n(0.726018)^{n+1}/6N$ for $n\ge100$. This lower bound is $\Omega((1.452036)^n/n)$, and it is greater than $1$. This proves (i) and (ii), and it proves (iii) for $n\ge100$.

Let $16\le N\le100$. By~\eqref{eq:vtsize} and~\eqref{eq:betanu}, the inequality $\nu^*(n)-V_n\ge1$ follows from
\begin{equation}\label{eq:finite}
2^{N-1}\,\lb_N\ge N+\sum_{\substack{j\mid N,\ j>1\\ j\ \mathrm{odd}}}\varphi(j)\,2^{N/j-1},
\end{equation}
and evaluating~\eqref{eq:dp} shows that~\eqref{eq:finite} holds for each of these $85$ values of $N$. Hence $\nu^*(n)-V_n\ge1$ for $15\le n\le99$. For $n\le14$, Kulkarni and Kiyavash~\cite[Table I(a)]{KK13} computed $\lfloor\nu^*(n)\rfloor$. It equals $V_n$ for $n\le6$ and for $n=8$, and it is at least $V_n+1$ for $n=7$ and for $9\le n\le14$. This proves (iii).
\end{proof}

\subsection{A Dual Description of the Largest Normalized Mass}

The numbers $\beta_N$ have a dual description in terms of the ball-sum operator.

\begin{proposition}\label{prop:dual}
Let $n\ge1$, and let $d_n^+$ be the minimum of $\E\,|1-\B w(X_n)|$ over all functions $w:\{0,1\}^{n-1}\to[0,\infty)$. Then
\begin{align}
\beta_N&=\min_{w:\{0,1\}^{n-1}\to\mathbb R}\E\,|1-\B w(X_n)|,\label{eq:signed}\\
\beta_N&\le d_n^+\le\frac{\nu^*(n)}{L_n}-1\le n\,d_n^+.\label{eq:pos}
\end{align}
\end{proposition}

\begin{proof}
For $f:\{0,1\}^n\to\mathbb R$ and $w:\{0,1\}^{n-1}\to\mathbb R$, we have $\sum_xf(x)\,\B w(x)=\sum_yw(y)\,\partial f(y)$. Hence the functions orthogonal to every $\B w$ are the balanced functions, and~\eqref{eq:signed} is the duality between the minimization of $\sum_x|1-\B w(x)|$ over $w$ and the maximization of $\sum_xf(x)$ over the balanced functions $f$ with $\|f\|_\infty\le1$. The first inequality of~\eqref{eq:pos} follows from~\eqref{eq:signed}. For the second, let $w$ be a fractional cover of mass $\nu^*(n)$. Then $\B w\ge1$, and~\eqref{eq:sum} gives $\E\,|1-\B w(X_n)|=\nu^*(n)/L_n-1$.

For the third, let $w\ge0$ and $\chi=1-\B w$. As in the proof of Lemma~\ref{lem:repair}, the function $y\mapsto w(y)+\chi(y0)^++\chi(y1)^+$ is a fractional cover. By~\eqref{eq:sum}, its mass is $L_n\bigl(1-\E\,\chi(X_n)+N\,\E\,\chi(X_n)^+\bigr)$, which is at most $L_n\bigl(1+n\,\E\,|\chi(X_n)|\bigr)$.
\end{proof}

By~\eqref{eq:pos}, the sequences $(\nu^*(n)/L_n-1)^{1/n}$ and $(d_n^+)^{1/n}$ have the same limit points. By~\eqref{eq:delta} and $\beta>2^{-2/3}$, these are also the limit points of $(\nu^*(n)/V_n-1)^{1/n}$. By~\eqref{eq:signed} and Theorem~\ref{thm:growth}, the $n$th root of the minimum in~\eqref{eq:signed} tends to $\beta$. Hence
\begin{equation}\label{eq:equiv}
\lim_{n\to\infty}\Bigl(\frac{\nu^*(n)}{V_n}-1\Bigr)^{1/n}=\beta\quad\text{if and only if}\quad\lim_{n\to\infty}(d_n^+)^{1/n}=\beta.
\end{equation}

\section{Conclusion}

Whether the Varshamov--Tenengolts code $\VT_0(n)$ is a largest binary code that corrects a single deletion has been open since Levenshtein showed that it is asymptotically optimal. The relative gap $A(n)/V_n-1$ was known to be $O(1/n^2)$. We gave a computation-free proof that it is at most $n(17/20)^n$ for every $n\ge1$, by a fractional cover whose mass is known in closed form. With computation, we proved that it is $O(n\,(0.74104)^n)$. The Varshamov--Tenengolts codes are therefore optimal up to an exponentially small factor at every length. The improvement to $0.74104$ uses a closed form for the generating function of the history polynomials, which reduces the moments of these polynomials to a recurrence with factorially decaying coefficients.

Both upper bounds are bounds on the fractional relative gap $\nu^*(n)/V_n-1$, and we proved the first lower bound on it for general $n$, which is $(0.726018)^{n+1}/6$ for $n\ge100$. The fractional relative gap therefore decays exponentially with a base between $0.726018$ and $0.74104$. The lower bound is obtained from balanced functions, whose largest normalized mass $\beta_N$ decays exponentially with a base $\beta$ that satisfies $0.726018<\beta\le0.74104$.

For the difference, these bounds give $A(n)-V_n=O((1.48208)^n)$, where $O(2^n/n^3)$ was known, and $\nu^*(n)-V_n=\Omega((1.452036)^n/n)$. We have $\nu^*(n)-V_n<1$ if and only if $n\le6$ or $n=8$, which was known only among the lengths $n\le14$.

By Theorem~\ref{thm:growth}, the base of the exponential decay of the fractional relative gap lies between $\beta$ and $0.74104$. The value of $\beta$ is open, and it is open whether the limit of $(\nu^*(n)/V_n-1)^{1/n}$ exists and equals $\beta$. By~\eqref{eq:equiv}, the second question asks whether the condition $w\ge0$ changes the base of the exponential decay of the minimum of $\E\,|1-\B w(X_n)|$.

\section*{Acknowledgment}
Research of Y.~M.~Chee supported by SUTD Grant SKI 2021\_07\_04.

\section*{Declaration of Generative AI Use}
During the preparation of this work, the authors used the large language models Claude Opus 5.5 (Anthropic). The models were used for literature searches, for writing and running the programs, and for assistance in drafting and editing the text. The authors checked every proof and computation and take full responsibility for the content of the paper.

\appendix
\section{The Computation for Lemma~\ref{lem:first}}\label{app:first}

This appendix proves~\eqref{eq:truncated}. Let $\eta_1,\eta_2,\dots$ be independent uniformly random signs, and let $\hat T_m$ be defined by~\eqref{eq:recurrence} with $\hat a_i$ in place of $a_i$, so that $\|\hat S_m\|_1=\E\,|\hat T_m|$. For $\eta\in\{1,-1\}$, let $\Theta_\eta$ be the $6\times6$ matrix whose first row is $(\eta\hat a_1,\hat a_2,\eta\hat a_3,\hat a_4,\eta\hat a_5,\hat a_6)$, whose entries on the subdiagonal are $1$, and whose other entries are $0$. Let $\be_j$ be the $j$th standard basis vector of $\mathbb R^6$. Then $\hat T_m$ is the first coordinate of $\Theta_{\eta_m}\cdots\Theta_{\eta_1}\be_1$.

Let $\Delta$ be the diagonal matrix with diagonal entries $2^0,2^1,2^3,2^6,2^9,2^{12}$, and let $\Psi_\eta=\Delta\,\Theta_\eta^{\mathsf T}\Delta^{-1}$. We write vectors of $\mathbb R^6$ in bold type, with coordinates $\bv=(v_1,\dots,v_6)$ and $\|\bv\|_\infty=\max_j|v_j|$. For $\bv\in\mathbb R^6$ and $m\ge0$, let
\[
\Omega_m(\bv)=\E\,\bigl|\be_1^{\mathsf T}\Psi_{\eta_m}\cdots\Psi_{\eta_1}\bv\bigr|.
\]
Then $\Omega_0(\bv)=|v_1|$, each function $\Omega_m$ is even, positively homogeneous, and convex, and
\begin{equation}\label{eq:Omegarec}
\Omega_{m+1}(\bv)=\frac12\bigl(\Omega_m(\Psi_{1}\bv)+\Omega_m(\Psi_{-1}\bv)\bigr).
\end{equation}
Since $\Delta\be_1=\be_1$ and the signs are independent and identically distributed, we have $\Omega_m(\be_1)=\E\,|\be_1^{\mathsf T}\Theta_{\eta_1}\cdots\Theta_{\eta_m}\be_1|=\E\,|\hat T_m|$.

Let $G=128$. A \emph{grid point} is a vector $\bx/G$ with $\bx\in\mathbb Z^6$ and $\|\bx\|_\infty=G$. Let $\bv\in\mathbb R^6$ be a vector with $\|\bv\|_\infty=1$ that has a coordinate equal to $1$. Let $\ba^{(0)}\in\mathbb Z^6$ be the vector of the integer parts of the coordinates of $G\bv$, and let $q_1\ge\dots\ge q_6$ be the fractional parts of these coordinates in nonincreasing order, where $q_i$ belongs to the coordinate $j_i$. Let $\ba^{(i)}=\ba^{(i-1)}+\be_{j_i}$ for $1\le i\le6$. Then
\begin{equation}\label{eq:interp}
G\bv=\sum_{i=0}^{6}\lambda_i\,\ba^{(i)},\quad\text{where }\lambda_0=1-q_1,\ \lambda_i=q_i-q_{i+1}\text{ for }1\le i\le5,\text{ and }\lambda_6=q_6.
\end{equation}
The weights $\lambda_i$ are nonnegative and their sum is $1$. The coordinate of $G\bv$ that equals $G$ has the fractional part $0$, so $\ba^{(i)}/G$ is a grid point whenever $\lambda_i>0$. For a nonzero $\by\in\mathbb R^6$, let $\by^\circ$ be the vector $\by/\|\by\|_\infty$ or $-\by/\|\by\|_\infty$ for which the first coordinate of largest absolute value is $1$. Since $\Omega_m$ is even, positively homogeneous, and convex,~\eqref{eq:interp} for $\bv=\by^\circ$ gives
\begin{equation}\label{eq:convex}
\Omega_m(\by)\le\|\by\|_\infty\sum_{i=0}^{6}\lambda_i\,\Omega_m\bigl(\ba^{(i)}/G\bigr).
\end{equation}

The file \texttt{grid\_6\_128.txt} of the repository lists a set $\Gamma$ of $482458$ grid points, with a positive integer $\omega_{\bx}$ for each $\bx/G\in\Gamma$. The set $\Gamma$ contains $\be_1$, and we write $\omega_*$ for the integer of $\be_1$. Let $\bx/G\in\Gamma$. For $\eta\in\{1,-1\}$ with $\Psi_\eta\bx\ne\mathbf 0$, let $\lambda_i$ and $\ba^{(i)}$ be as in~\eqref{eq:interp} for $\bv=(\Psi_\eta\bx/G)^\circ$. The program \texttt{verify\_grid.py} checks that every point $\ba^{(i)}/G$ with $\lambda_i>0$ belongs to $\Gamma$, and that
\begin{align}
|x_1|\,\omega_*&\le G\,C_0\,\omega_{\bx},\label{eq:gridbase}\\
\frac12\sum_{\eta\in\{1,-1\}}\|\Psi_\eta\bx/G\|_\infty\sum_{i=0}^{6}\lambda_i\,\omega_{\ba^{(i)}}&\le\rho\,\omega_{\bx},\label{eq:gridstep}
\end{align}
where $x_1$ is the first coordinate of $\bx$, and the term for $\eta$ in~\eqref{eq:gridstep} is $0$ if $\Psi_\eta\bx=\mathbf 0$. The program uses integers only, and it rounds each coefficient of an integer $\omega_{\ba^{(i)}}$ on the left-hand side of~\eqref{eq:gridstep} upward to a multiple of $2^{-40}$.

We claim that $\Omega_m(\bx/G)\le C_0\,\rho^m\,\omega_{\bx}/\omega_*$ for every $\bx/G\in\Gamma$ and every $m\ge0$. For $m=0$, this is~\eqref{eq:gridbase}. The induction step follows from~\eqref{eq:Omegarec}, \eqref{eq:convex}, and~\eqref{eq:gridstep}. At the point $\be_1$, the claim is~\eqref{eq:truncated}. The program also checks~\eqref{eq:tailcert}.

\section{The Computation for Lemma~\ref{lem:third}}\label{app:third}

This appendix describes the evaluation of the right-hand side of~\eqref{eq:Rbound} for the parameters in the proof of Lemma~\ref{lem:third}. By~\eqref{eq:recurrence}, we have $\|S_j\|_3^3=\E\,|T_j|^3$, where the mean is over the $2^j$ sequences of signs $\eta_1,\dots,\eta_j$. Let $k<m\le K$. By~\eqref{eq:R} and~\eqref{eq:coeffs}, the coefficient of $R_m$ at a word of length $m$ is, up to its sign,
\begin{equation}\label{eq:Rcoef}
\sum_{\substack{0\le j\le k\\ m-j\ \mathrm{even}}}a_{m-j}\,T_j+\eta_m\sum_{\substack{0\le j\le k\\ m-j\ \mathrm{odd}}}a_{m-j}\,T_j,
\end{equation}
where $T_j$ is formed from the signs $\eta_1,\dots,\eta_j$. Hence $\|R_m\|_3^3$ is the mean of the cube of the absolute value of~\eqref{eq:Rcoef} over the $2^{k+1}$ choices of the signs $\eta_1,\dots,\eta_k$ and $\eta_m$.

The program \texttt{verify\_third\_moment.py} evaluates these means with integers. It replaces $a_j$ by $2^{-40}\lfloor2^{40}a_j\rfloor$ for $1\le j\le K$, and it rounds each computed value of $T_j$ and of~\eqref{eq:Rcoef} toward zero to a multiple of $2^{-40}$. Let $\tilde T_m$ be the rounded value of $T_m$. Since $\sum_{j\ge1}a_j=1$, the numbers $T_m$ and $\tilde T_m$ have absolute value at most $1$, and induction on $m$ gives
\[
|T_m-\tilde T_m|\le\frac{m(m+3)}{2^{41}},\quad\text{for }0\le m\le k.
\]
In the same way, the rounded value of~\eqref{eq:Rcoef} differs from~\eqref{eq:Rcoef} by at most $k(k+3)/2^{41}+(k+2)/2^{40}$. For each of the norms $\|S_j\|_3$ and $\|R_m\|_3$, the program takes the cube root of the mean of the cubes of the absolute values of the rounded values, rounds it upward to a multiple of $10^{-10}$, and adds the corresponding error bound. By the Minkowski inequality, the result is an upper bound for the norm. With these upper bounds, the largest value of the right-hand side of~\eqref{eq:Rbound} over the $39$ values of $s$ is less than $0.91523$, and it is attained at $s=31/200$.

\section{The Functions of Lemmas~\ref{lem:small} and~\ref{lem:renewalcert}}\label{app:lower}

The functions $f_7$ and $f_8$ of Lemma~\ref{lem:small} are invariant under complementation of words, so Tables~\ref{tab:f7} and~\ref{tab:f8} list their values at the words whose first symbol is $0$.

\begin{table}[ht]
\centering
\renewcommand{\arraystretch}{1.25}
\caption{The balanced function $f_7$. The entry in row $x_2x_3x_4$ and column $x_5x_6x_7$ is $f_7(0x_2\cdots x_7)$.}\label{tab:f7}
\begin{tabular}{c@{\qquad}rrrrrrrr}
\toprule
$x_2x_3x_4$ & $000$ & $001$ & $010$ & $011$ & $100$ & $101$ & $110$ & $111$\\
\midrule
$000$ & $1$ & $0$ & $-1$ & $1$ & $0$ & $-1$ & $1$ & $1$\\
$001$ & $1$ & $0$ & $1$ & $0$ & $-1$ & $-1$ & $0$ & $1$\\
$010$ & $0$ & $-1$ & $1$ & $0$ & $-1$ & $-1$ & $1$ & $-1$\\
$011$ & $-1$ & $1$ & $1$ & $0$ & $0$ & $-1$ & $0$ & $1$\\
$100$ & $-1$ & $1$ & $0$ & $-1$ & $-1$ & $1$ & $-1$ & $-1$\\
$101$ & $1$ & $1$ & $-1$ & $1$ & $0$ & $1$ & $0$ & $-1$\\
$110$ & $1$ & $-1$ & $0$ & $1$ & $0$ & $-1$ & $-1$ & $0$\\
$111$ & $1$ & $0$ & $1$ & $1$ & $-1$ & $-1$ & $1$ & $0$\\
\bottomrule
\end{tabular}
\end{table}

\begin{table}[ht]
\centering
\renewcommand{\arraystretch}{1.25}
\caption{The balanced function $f_8$. The entry in row $x_2x_3x_4$ and column $x_5x_6x_7x_8$ is $4f_8(0x_2\cdots x_8)$.}\label{tab:f8}
\footnotesize\setlength{\tabcolsep}{4pt}\begin{tabular}{c@{\quad}rrrrrrrrrrrrrrrr}
\toprule
$x_2x_3x_4$ & $0000$ & $0001$ & $0010$ & $0011$ & $0100$ & $0101$ & $0110$ & $0111$ & $1000$ & $1001$ & $1010$ & $1011$ & $1100$ & $1101$ & $1110$ & $1111$\\
\midrule
$000$ & $4$ & $4$ & $-4$ & $4$ & $1$ & $-4$ & $4$ & $4$ & $-4$ & $1$ & $1$ & $-4$ & $4$ & $2$ & $-3$ & $4$\\
$001$ & $-4$ & $3$ & $0$ & $-1$ & $-1$ & $1$ & $-1$ & $-3$ & $4$ & $-4$ & $-4$ & $4$ & $4$ & $1$ & $-4$ & $4$\\
$010$ & $3$ & $1$ & $-4$ & $4$ & $4$ & $0$ & $-4$ & $4$ & $-4$ & $-2$ & $3$ & $-2$ & $-2$ & $2$ & $2$ & $-4$\\
$011$ & $4$ & $2$ & $0$ & $-4$ & $-2$ & $2$ & $4$ & $-1$ & $4$ & $-2$ & $-3$ & $4$ & $4$ & $-4$ & $-3$ & $4$\\
$100$ & $-4$ & $-1$ & $3$ & $-3$ & $-4$ & $-1$ & $-2$ & $-1$ & $2$ & $0$ & $4$ & $2$ & $-1$ & $-2$ & $1$ & $2$\\
$101$ & $1$ & $-3$ & $4$ & $4$ & $2$ & $-3$ & $-4$ & $2$ & $-4$ & $4$ & $-2$ & $-3$ & $0$ & $3$ & $4$ & $-4$\\
$110$ & $4$ & $0$ & $-3$ & $-3$ & $-4$ & $2$ & $4$ & $-4$ & $0$ & $0$ & $-1$ & $2$ & $-1$ & $-3$ & $-1$ & $-1$\\
$111$ & $-4$ & $4$ & $0$ & $0$ & $4$ & $-3$ & $2$ & $4$ & $-3$ & $-1$ & $4$ & $-2$ & $-4$ & $3$ & $-4$ & $4$\\
\bottomrule
\end{tabular}
\end{table}

We now define the functions $g_k$ of Lemma~\ref{lem:renewalcert}. We use the linear map $\partial$ on $\Rs$ from Section~5 and the series $\se$ from Section~4. For a word $x$ and a symbol $b$, the words of $D(bx)$ are the words $by$ with $y\in D(x)$, and the word $x$, which has the form $by$ if and only if $b=x_1$. Hence, for every element $\gamma$ of $\Rs$ that is homogeneous of positive degree, we have
\begin{equation}\label{eq:commute}
\partial(\se\gamma)=\se\,\partial\gamma+\gamma.
\end{equation}
By Lemma~\ref{lem:balls}(ii), we also have $\partial(\se^i)=(i+1)\,\se^{i-1}$ for $i\ge1$.

\begin{lemma}\label{lem:rightinv}
Let $m\ge0$, and let $\gamma\in\Rs$ be homogeneous of degree $m$. Let
\[
\sJ_m\gamma=\sum_{j=0}^{m-1}\frac{(-1)^j}{(j+1)!}\,\se^{j+1}\,\partial^j\gamma+\frac{(-1)^m}{(m+2)\,m!}\,\se^{m+1}\,\partial^m\gamma.
\]
Then $\partial\,\sJ_m\gamma=\gamma$.
\end{lemma}

\begin{proof}
For $m=0$, the sum is empty and $\partial(\se)=2\eps$. Let $m\ge1$. By~\eqref{eq:commute}, we have $\partial(\se^i\gamma')=\se^i\,\partial\gamma'+i\,\se^{i-1}\gamma'$ for every element $\gamma'$ of $\Rs$ that is homogeneous of positive degree. Applying this identity to the terms of the sum gives a telescoping sum, whose value is $\gamma+(-1)^{m-1}\se^m\,\partial^m\gamma/m!$. Since $\partial^m\gamma$ is a multiple of $\eps$ and $\partial(\se^{m+1})=(m+2)\,\se^m$, the image of the last term of $\sJ_m\gamma$ under $\partial$ is $(-1)^m\,\se^m\,\partial^m\gamma/m!$.
\end{proof}

Let $14\le k\le21$. The file \texttt{multi21\_best.txt} lists the values of an integer-valued function $\hat g_k$ at the words of length $k$ whose first symbol is $0$, and we extend $\hat g_k$ to $\{0,1\}^k$ so that it is invariant under complementation of words. Let
\[
\tilde g_k=22!\,\bigl(\hat g_k-\sJ_{k-1}\,\partial\hat g_k\bigr).
\]
By Lemma~\ref{lem:rightinv}, the function $\tilde g_k$ is balanced. Its values are integers, because the denominators in $\sJ_{k-1}$ divide $22!$. Let
\[
\Xi=\max_{x\in\{0,1\}^{21}}\ \sum_{k=14}^{21}|\tilde g_k(x_1\cdots x_k)|\quad\text{and}\quad g_k=\frac{\tilde g_k}{\Xi}.
\]
Then the functions $g_k$ are balanced, they satisfy~\eqref{eq:prefix}, and $\ns(g_k)=\sigma(\tilde g_k)/2^k\,\Xi$. The program \texttt{verify\_balanced.cpp} computes the functions $\tilde g_k$ with integers, checks that the load of $\tilde g_k$ vanishes at every word of length $k-1$, and computes $\Xi$ and the masses $\sigma(\tilde g_k)$. The program \texttt{check.py} checks~\eqref{eq:strictrenewal} with rational numbers. The program \texttt{verify\_finite\_lower.py} checks the loads, the values, and the masses of $f_7$ and $f_8$, the inequalities~\eqref{eq:seeds}, and the inequalities~\eqref{eq:finite}.

\end{document}